\documentclass[11pt,letterpaper]{article}
\usepackage[margin=1.02in]{geometry}
\usepackage{amsmath,amssymb,amsthm,tikz,needspace}
\usepackage[hidelinks]{hyperref}
\hypersetup{pdftitle={Exact Incompressibility and an Approximation Lower Bound for Three-Terminal Power-Law Networks},pdfauthor={Yixuan Chen}}
\newtheorem{theorem}{Theorem}[section]
\newtheorem{lemma}[theorem]{Lemma}
\newtheorem{proposition}[theorem]{Proposition}
\newcommand{\R}{\mathbb R}
\newcommand{\tests}{\mathcal T}
\newcommand{\ev}{\mathcal V}
\newcommand{\one}{\mathbf 1}
\newcommand{\triE}{F_{\triangle}}
\newcommand{\norm}[1]{\lVert #1\rVert_\infty}
\newcommand{\sgn}{\operatorname{sgn}}

\newcommand{\step}[1]{\par\medskip\noindent\textit{#1.}\enspace}
\allowdisplaybreaks[2]
\begin{document}
\title{Exact Incompressibility and an Approximation Lower Bound for Three-Terminal Power-Law Networks}
\author{Yixuan Chen\\[2pt]\small Qiuzhen College, Tsinghua University, No. 1 Tsinghua Yuan,\\
\small Haidian District, Beijing 100084, P. R. China\\
\small\texttt{chenyixu25@mails.tsinghua.edu.cn}}
\date{}
\maketitle
\begin{abstract}
For a finite network with three labelled terminals, let $F_G(f)$ be the minimum of $\sum_{e=vw}c_e|u(v)-u(w)|^p$ over extensions $u$ of the terminal voltages $f$, where $c_e>0$ and $1<p<\infty$. Fix $p\ne2$. At any $m+1$ prescribed distinct tests $(0,s_i,1)$, $0<s_i<1$, there is a positive weighting of $K_{3,m+1}$ whose energy vector has positive distance from those of all networks of the same exponent with at most $m$ edges. This extends the gas-flow result for $p=3/2$ and answers Raber's question for homogeneous power laws. For every sufficiently small $\varepsilon>0$, we also construct a parallel sum of $O_p(\varepsilon^{-1/3})$ three-arm stars for which relative boundary-energy error at most $\varepsilon$ requires at least $c_p\varepsilon^{-1/3}/\log(1/\varepsilon)$ edges, even with arbitrary replacement topology and positive conductances.
\end{abstract}

\section{Introduction}
Suppose a component is connected to the rest of an electrical circuit at three terminals. A replacement is exact if it draws the same current at each terminal for every choice of the three voltages. For linear resistors, Kron reduction leaves at most one resistor between each pair of terminals, regardless of the size of the original component \cite{dorfler}. Does any uniform bound on the number of edges survive for nonlinear resistors?

The same question arises in steady gas transport. In a standard pipe model the drop in squared pressure is proportional to the flow times its absolute value \cite[Example 3.4]{raber}. Klimm, Pfetsch, Raber and Skutella proved that for this law no fixed edge budget suffices for all three-terminal networks \cite{klimm}. The proof counts the points on a line of terminal loads at which the potential response fails to be twice continuously differentiable \cite[Lemmas 4.13 and 4.16, Theorem 4.17]{raber}. Raber asked whether this obstruction extends to every homogeneous degree $r>0$, $r\ne1$, and suggested investigating approximate equivalence \cite[\S4.4]{raber}. Our first theorem answers the exact question. For approximation we specify a relative error in energy and bound the required number of edges.

Throughout, a network is a finite undirected graph $G=(V,E)$ with positive conductances $c_e$, distinct labelled terminals $B=\{1,2,3\}$ and common exponent $1<p<\infty$. The source and replacement networks are connected unless explicitly stated otherwise. Parallel edges may be combined by adding conductances, and loops contribute zero. An edge count always counts the edges present in the specified representation. An internal vertex is a vertex of $V\setminus B$. Given $f=(f_a)_{a\in B}\in\R^B$, where \(f\) is the potentials on the labelled terminals. $F_G(f)$ denotes the minimum energy in the abstract. Two networks of the same exponent are exactly equivalent if $F_H(f)=F_G(f)$ for all $f$. Section~\ref{sec:pre} proves the equivalence with both terminal-current and terminal-load formulations.

The graph $K_{3,N}$ is the complete bipartite graph with bipartition $B$ and $N$ internal vertices. Each internal vertex is the centre of a three-arm star. The $N$ stars share only their terminals. Write $f(s)=(0,s,1)$ in terminal order $1,2,3$. The notation $O_p(\cdot)$ allows a multiplicative constant depending only on $p$, and $\log$ denotes the natural logarithm.
\begin{theorem}[Separation at prescribed voltages]\label{th:exact}
Fix $p\ne2$. Let $m\ge1$ be an integer and let $s_1,\ldots,s_{m+1}\in(0,1)$ be pairwise distinct. There exist positive conductances on $G=K_{3,m+1}$ and $\xi>0$ such that every three-terminal network $H$ of exponent $p$ with $|E(H)|\le m$ satisfies
\[
 \max_{1\le i\le m+1}|F_H(f(s_i))-F_G(f(s_i))|\ge\xi .
\]
If $p=2$, every three-terminal network is exactly equivalent to a network with at most three edges.
\end{theorem}
The tests can be prescribed before the conductances of $G$ are chosen. The gap $\xi$ may depend on $p$, $m$ and the tests. Our proof gives separation even from disconnected competitors, including when $m=1$.

For $0<\varepsilon<1$, call $H$ a relative $\varepsilon$-approximation to $G$ if
\begin{equation}\label{eq:approx}
 |F_H(f)-F_G(f)|\le\varepsilon F_G(f)\qquad(f\in\R^B).
\end{equation}
For $M_p^\star(\varepsilon)$, take the minimum number of edges in such a replacement $H$, then the supremum of that minimum over all $N\ge1$ and all positive weightings of $K_{3,N}$. The minimum exists because $G$ itself is admissible. Define $\triE(f)=\sum_{1\le a<b\le3}|f_a-f_b|^p$.
\begin{theorem}[Approximation lower bound]\label{th:approx}
Fix $p\ne2$. There are constants $c_p,C_p>0$ and $0<\varepsilon_p<1$ such that for each $0<\varepsilon<\varepsilon_p$ there are integers $1\le n,N\le C_p\varepsilon^{-1/3}$, tests $3/8<s_1<\cdots<s_n<5/8$, and a positive weighting $G$ of $K_{3,N}$ satisfying
\begin{equation}\label{eq:compare}
 2^{-p}\triE(f)\le F_G(f)\le65\triE(f)\qquad(f\in\R^B).
\end{equation}
For every three-terminal network $H$ of exponent $p$,
\[
 \max_{1\le i\le n}\frac{|F_H(f(s_i))-F_G(f(s_i))|}{F_G(f(s_i))}\le\varepsilon
 \quad\Longrightarrow\quad |E(H)|\ge c_p\frac{\varepsilon^{-1/3}}{\log(1/\varepsilon)}.
\]
Consequently $M_p^\star(\varepsilon)\ge c_p\varepsilon^{-1/3}/\log(1/\varepsilon)$.
\end{theorem}
The source has $3N=O_p(\varepsilon^{-1/3})$ edges. Even when the topology may be redesigned, the ratio of its size to the smallest admissible replacement size is at most $O_p(\log(1/\varepsilon))$ on these instances.

Other notions of network reduction preserve different data. For terminal cuts, Krauthgamer and Rika give a lower bound using the rank of a cutset--edge incidence matrix \cite[Lemma 3.2 of the preprint]{rika}. For feasible multicommodity demands, unbounded size at a fixed terminal count was proved by Krauthgamer and Mosenzon \cite{mosenzon}. Van der Schaft, Besselink and Huijzer give conditions for Kron reduction when more general nonlinear edge potentials are permitted \cite[Theorems 1 and 2]{schaft}. Cao, Gu and Qiu compare finite-set trace $p$-energies with pair energies up to factors depending on $p$ and the number of terminals \cite[Proposition 2.2(c) and Corollary 2.7]{cao}. Sparse positive reweighting of a given list of stars also follows from the theorem of Jambulapati, Lee, Liu and Sidford on sums of powers of seminorms \cite[Theorem 1.3 of the extended version]{jlls}. We explain its hypotheses in Section~\ref{sec:stars}.

Section~\ref{sec:pre} establishes the boundary identities, the linear reduction, and a covering bound for competitors. In Section~\ref{sec:stars}, varying a single star produces singular powers at the test voltages. This gives a spanning family of energy vectors and proves Theorem~\ref{th:exact}. Fourth differences of the same star family produce an $n$-dimensional cube of radius $c_*n^{-3}$. A related exponent occurs in Siegel's upper bound for positive mixtures of univariate truncated quadratics \cite[Theorem 2, $d=1$, $k=2$]{siegel}. Section~\ref{sec:volume} compares the volume of our cube with the covering bound to prove Theorem~\ref{th:approx}.

\section{Boundary energies and a finite cover}\label{sec:pre}
A network is a finite undirected graph $G=(V,E)$ with vertex set \(V\) and edge set \(E\). We assign each edge \(e\in E\) with a positive conductance $c_e>0$ and choose three distinct vertices labelled as terminals $B=\{1,2,3\}$. We choose an orientation of each edge and denote the corresponding oriented edge set as $E^{or}:=\{(x,y)|\{x,y\}\in E\}$. Let $D:\R^V\to\R^{E^{or}}$ be the signed incidence operator and \(u:V\to \mathbb{R}\) be the potentials on vertices, we define the \emph{difference of the potentials} along an edge $e$ from $v$ to $w$ as $(Du)_e=D_eu=u(v)-u(w)$. Let $D^\top$ denote its transpose. Let $1<p<+\infty$ be a fixed exponent, we define the \emph{$p$-energy} of the potential $u$ as
\begin{equation}\label{eq:energy}
 E_c(u)=\sum_{e\in E}c_e|D_eu|^p,
 \end{equation}
 and
\emph{the minimal $p$-energy} $F_G(f)$ under a fixed potential $f=(f_a)_{a\in B}\in \mathbb{R}^B$, where \(\{f_a\}\) are the potentials on the labelled terminals, as
 \begin{equation}\label{eq:minimal_E}
 \qquad F_G(f)=\min_{u|_B=f} E_c(u).
\end{equation}
Note that the $p$-energy is independent of the orientation.

Put $J_p(t)=\sgn(t)|t|^{p-1}$ with $J_p(0)=0$. For a minimizer $u$ achieving  (\ref{eq:minimal_E}), we write the signed current as $I_e=c_eJ_p(D_eu)$, and $I_B^G(f)=(D^\top I)|_B$, here $I=(I_e)_{|E|\times 1}$, is the net current injected into the network at its terminals. Note that reversing an edge reverses $I_e$ while leaveing $D^\top I$ invariant. 

In Raber's notation \cite{raber}, with $r=1/(p-1)$, the inverse edge law is $D_eu=c_e^{-r}\sgn(I_e)|I_e|^r$. Raber writes $\beta_e=c_e^{-r}$ for the resistance, so $r=2$ corresponds to $p=3/2$ and $r=1$ to $p=2$ in our definition, respectively.
 
For a list $\tests=(f^{(1)},\ldots,f^{(n)})$ of terminal vectors, with each $f^{(i)}=(f^{(i)}_a)_{a\in B}\in\R^B$, let
\[
 \ev_{\tests}(G)=\big(F_G(f^{(1)}),\ldots,F_G(f^{(n)})\big)\in\R^n
\]
be the vector consisting of the minimal $p$-energy accordingly. We use notations $q=\frac{p}{p-1}$ for the conjugate exponent of $p$, $\norm{x}=\max_{1\le i \le n}|x_i|$ for the $\infty$-norm of a vector $v \in \mathbb{R}^n$, and $\one$ for the vector of ones on the indicated set.

\begin{lemma}[Boundary energy and current]\label{lem:current}
The minimum in \eqref{eq:energy} is attained by a unique voltage on a connected network. Its terminal current satisfies
\[
 \sum_{a\in B}(I_B^G(f))_a=0,\qquad F_G(f)=f\cdot I_B^G(f),\qquad
 \nabla F_G(f)=pI_B^G(f).
\]
\end{lemma}
\begin{proof}
Let $l=\min_{a\in B}f_a$ and $h=\max_{a\in B}f_a$. The projection $T(t)=\max\{l,\min\{t,h\}\}$ equals $l$ below $l$ and $h$ above $h$. It fixes $[l,h]$ and is $1$-Lipschitz. For every extension $v$, $T\circ v$ is an extension with no larger energy. The minimum is attained on the compact box of extensions valued in $[l,h]$. If two minimizers $u,v$ differed on any edge drop, strict convexity of $|t|^p$ and $c_e>0$ would make $(u+v)/2$ strictly better. Thus $D(u-v)=0$. Connectedness and the common boundary values give $u=v$. On a disconnected graph the same argument gives unique drops on all positive edges. The voltage is unique on components meeting $B$, and any constant minimizes on a component disjoint from $B$. These observations justify the use of clamped minimizers below, also after deleting zero-weight edges.

Differentiating $E_c$ in each internal coordinate gives $(D^\top I)|_{V\setminus B}=0$ (Kirchhoff's law). Hence, writing $I_B=I_B^G(f)$, every $w\in\R^V$ satisfies
\[
 \sum_{e\in E}I_eD_ew=(D^\top I)\cdot w=I_B\cdot w|_B.
\]
Set $w=\one$ and then $w=u$, using $I_eD_eu=c_e|D_eu|^p$. This gives the first two identities.

For a perturbation $b\in\R^B$, extend $b$ by zero on internal vertices to $\widehat b$ and let $v$ minimize at $f+b$. The supporting-line inequality for $|t|^p$ gives $E_c(v)-E_c(u)\ge p\sum_e I_eD_e(v-u)=pI_B\cdot b$. Testing $u+\widehat b$ at $f+b$ gives the reverse bound up to a remainder:
\[
 F_G(f+b)-F_G(f)\le E_c(u+\widehat b)-E_c(u)=p I_B\cdot b+o(\norm b).
\]
The remainder follows from differentiability of each of finitely many edge terms, also at zero since $p>1$. This proves differentiability and the gradient formula.
\end{proof}

\step{Grounded voltages and prescribed loads}
The identities imply $F_G=F_H$ if and only if $I_B^G=I_B^H$ at every voltage. To identify Raber's inverse response \cite[Proposition 4.1 and Definition 4.2]{raber}, ground terminal $1$ by setting its potential to zero. For any load $b\in\R^B$ with $\sum_a b_a=0$, minimize on $u(1)=0$ the function
\[
 u\longmapsto p^{-1}E_c(u)-b\cdot u|_B .
\]
On this subspace $D$ is injective by connectedness. The continuous $E_c$ therefore has a positive minimum on its unit sphere, so $E_c(u)\ge C\norm u^p$ for some $C>0$. This gives coercivity because $p>1$. Strict convexity gives a unique minimizer. Its equations give zero current at internal vertices and current $b_a$ at terminals $a\ne1$. The remaining equation follows from $\sum_{v\in V}(D^\top I)_v=0$ and $\sum_a b_a=0$. Conversely, the extension minimizing at a grounded $f$ satisfies exactly these equations with $b=I_B^G(f)$, and hence minimizes this strictly convex functional. Thus the grounded voltage-to-current map and the load-to-grounded-voltage map are inverse bijections. Their equality between two networks is equivalent to equality of their boundary energies, since a common voltage shift does not change any drop.

For a nonnegative exterior energy $E_{\mathrm{ext}}(f)$ and fixed exterior voltages, \eqref{eq:approx} implies pointwise
\[
 (1-\varepsilon)(F_G+E_{\mathrm{ext}})\le F_H+E_{\mathrm{ext}}\le(1+\varepsilon)(F_G+E_{\mathrm{ext}}).
\]
Taking the infimum over interface voltages $f$ gives the same bounds for the minimized total energy.

\step{Two terminals and the linear case}
Adding a constant to an extension does not change its energy. Multiplying it by a real $t$ multiplies the energy by $|t|^p$. For $t\ne0$ the transformation is invertible, and for $t=0$ a constant extension has zero energy. Thus with just two terminals $F_G(f_1,f_2)=F_G(0,1)|f_1-f_2|^p$. For $p=2$, fix all voltages except that at an internal vertex with incident conductances $a_1,\ldots,a_d>0$ and adjacent voltages $v_1,\ldots,v_d$. Put $A=\sum_{j=1}^d a_j$ and $\bar v=A^{-1}\sum_{j=1}^d a_jv_j$. The minimum is at $z=\bar v$ and equals
\[
 \min_z\sum_{j=1}^da_j(v_j-z)^2
 =\sum_{j=1}^da_jv_j^2-\frac{(\sum_j a_jv_j)^2}{A}
 =\frac1A\sum_{1\le i<j\le d}a_i a_j(v_i-v_j)^2 .
\]
The last identity follows by expanding the double sum of squared differences. Replace the vertex by the indicated pair edges and add parallel conductances. This preserves the minimum for every assignment on the remaining vertices. Repetition leaves at most the three terminal pairs, proving the linear assertion of Theorem~\ref{th:exact}.

\Needspace{12\baselineskip}
\begin{lemma}[Covering the energy vectors]\label{lem:net}
Let $\tests=(f^{(1)},\ldots,f^{(n)})$ be a finite nonempty list in $\R^B$. Assume that for every $i$,
\[
 \max_{a\in B} f_a^{(i)}-\min_{a\in B} f_a^{(i)}\le1,
 \qquad f_a^{(i)}\ne f_b^{(i)}\ \Longrightarrow\ |f_a^{(i)}-f_b^{(i)}|\ge g
 \quad(a,b\in B)
\]
for one common $g>0$. Let $m\ge1$ be an integer and $U>0$. Consider vectors $\ev_{\tests}(H)$ with $|E(H)|\le m$ and $F_H(f^{(i)})\le U$ for every $i$. For $0<\delta<1$ these vectors lie in the union of the closed cubes $z+[-\delta,\delta]^n$, $z\in\mathcal N$, for a finite set satisfying
\begin{equation}\label{eq:net}
 |\mathcal N|\le(m+1)(2m+3)^{2m}\left(2+\frac{2mL}{\delta}\right)^m,
 \qquad L=\max\{1,(p-1)(U/g)^q\}.
\end{equation}
Disconnected graphs with three distinct labelled terminals are allowed in this estimate and as centres.
\end{lemma}
\begin{proof}
\step{Current on a single edge}
Fix one test $f$ and a clamped minimizer $u$. For $t\notin u(V)$, sum $(D^\top I)_v$ over $v$ with $u(v)>t$. Edges internal to this set cancel. Every crossing current flows from higher to lower voltage, so its outgoing contribution is $|I_e|$. Kirchhoff's law gives
\[
 J(t):=\sum_{e=vw} |I_e|\,\mathbf 1_{(\min(u(v),u(w)),\,\max(u(v),u(w)))}(t)
      =\sum_{a\in B:f_a>t}(I_B)_a .
\]
Here $\mathbf 1_S$ is the indicator of a set $S$. Integration of the finite sum gives $\int_{\R}J(t)\,dt=\sum_e|I_e||D_eu|=F_H(f)$. For an edge with $I_e\ne0$, take $t$ strictly between its endpoint voltages outside $u(V)$. By clamping, $t$ lies strictly between successive distinct terminal voltages. On that entire interval the right-hand side is constant, so $J$ is almost everywhere equal to the same value $J(t)\ge|I_e|$. The interval has length at least $g$. Thus
\begin{equation}\label{eq:currentbound}
 |I_e|\le F_H(f)/g\le U/g .
\end{equation}
This bound also covers zero currents. If all terminal values coincide, a constant extension already makes all currents zero.

\step{One conductance coordinate}
Fix an edge $e$ and hold all other conductances fixed, allowing previously removed edges to have weight zero. Write $F(c)$ for the energy when $e$ has weight $c$, and $u_c$ for a clamped minimizer. For $0\le c<b$, testing each minimizer in the other problem gives
\begin{equation}\label{eq:squeeze}
 (b-c)|D_eu_b|^p\le F(b)-F(c)\le (b-c)|D_eu_c|^p\le b-c.
\end{equation}
In particular $F$ is continuous at zero. At any $c>0$, along any sequence of positive weights tending to $c$, clamped minimizers have convergent subsequences. By continuity of the objective and of $F$, every limit minimizes at $c$. Any two such limits agree on the drop across $e$ because $c>0$ and $|t|^p$ is strictly convex. All subsequential limits of the drops thus coincide. Applying \eqref{eq:squeeze} on both sides of $c$ proves $F'(c)=|D_eu_c|^p$.

Use the strictly increasing coordinate
\[
 \vartheta(c)=
 \begin{cases}c,&0\le c\le1,\\2-c^{-1/(p-1)},&1\le c<\infty.\end{cases}
\]
It takes values in $[0,2)$. On $(0,1)$ the derivative of $F$ in this coordinate is at most one. For $c>1$, $\vartheta'(c)=(p-1)^{-1}c^{-q}$ and
\[
 \frac{dF}{d\vartheta}=(p-1)c^q|D_eu_c|^p=(p-1)|I_e|^q\le(p-1)(U/g)^q
\]
whenever $F(c)\le U$. Round each $\vartheta(c_e)$ down to a multiple of $\delta/(mL)$, one edge at a time, and use the inverse coordinate to recover its conductance. Along every rounding interval all test energies stay below $U$ by monotonicity. Split the interval at $c=1$ if needed. Continuity at the endpoints and the mean value theorem bound each coordinate error in energy by $L\delta/(mL)$. Over at most $m$ edges the total error in maximum norm is at most $\delta$. A rounded weight zero deletes the edge.

\step{Counting}
After deleting isolated internal vertices, a graph with at most $m$ edges uses at most $2m+3$ vertices, including the three terminals. Assign positions $1,2,3$ to the terminals and label any other vertices using the remaining slots. A list of $j\le m$ oriented edges has at most $(2m+3)^{2j}$ endpoint descriptions. Each position takes at most $2+2mL/\delta$ grid values since $0\le\vartheta<2$. Counting the empty list as well and summing this upper bound for $0\le j\le m$ gives \eqref{eq:net}. Different descriptions may yield the same vector.
\end{proof}

We record the local form of the implicit function theorem used below.
\begin{theorem}[Implicit function theorem]\label{th:ift}
Let $\Phi$ be $C^k$, $k\ge1$, on an open subset of $\R^d\times\R^h$ containing $(x_0,y_0)$. Suppose $\Phi$ takes values in $\R^h$, $\Phi(x_0,y_0)=0$, and the derivative $D_y\Phi(x_0,y_0)$ in the second variable is invertible. There are open neighborhoods $V_0$ of $x_0$ and $W_0$ of $y_0$, whose product lies in the domain, and a $C^k$ map $g:V_0\to W_0$ with $g(x_0)=y_0$. For $(x,y)\in V_0\times W_0$, $\Phi(x,y)=0$ if and only if $y=g(x)$. With $D_x$ the derivative in the first variable,
\[
 Dg(x)=-[D_y\Phi(x,g(x))]^{-1} D_x\Phi(x,g(x)).
\]
For a smooth $\Phi$ the branch is smooth.
\end{theorem}

\section{Parallel sums of three-arm stars}\label{sec:stars}
For $0<a<1$ and $\lambda>0$, let $S(a,\lambda)$ have conductances $(1-a)^{p-1},\lambda,a^{p-1}$ at terminals $1,2,3$, respectively. At terminal voltages $f(s)$ its energy is
\begin{equation}\label{eq:star}
 \begin{aligned}
 \phi_a(z)&=(1-a)^{p-1}|z|^p+a^{p-1}|1-z|^p,\\
 H_{a,\lambda}(s)&=F_{S(a,\lambda)}(f(s))
     =\min_{z\in\R}\{\phi_a(z)+\lambda|s-z|^p\}.
 \end{aligned}
\end{equation}
Here $z$ is the central voltage and primes on $\phi_a$ denote derivatives in $z$ with $a$ fixed. The function $\phi_a$ is strictly convex and $\phi_a'(a)=0$, so it has its unique minimum at $a$.
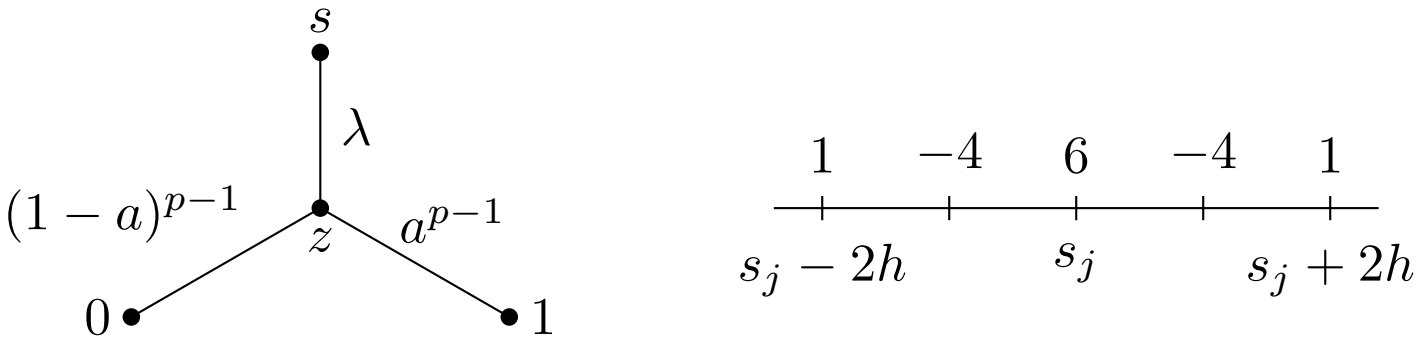
\begin{figure}[ht]
\centering
\begin{tikzpicture}[x=1cm,y=1cm,every node/.style={font=\small}]
\draw (0,0)--(-1.25,-.72) (0,0)--(1.25,-.72) (0,0)--(0,1.03);
\foreach \x/\y in {0/0,0/1.03,-1.25/-.72,1.25/-.72}\fill (\x,\y) circle (1.65pt);
\node[above] at (0,1.03) {$s$}; \node[below] at (0,0) {$z$};
\node[left] at (-1.25,-.72) {$0$}; \node[right] at (1.25,-.72) {$1$};
\node[right] at (0,.54) {$\lambda$}; \node[above left,inner sep=1pt] at (-.47,-.27) {$(1-a)^{p-1}$};
\node[above right,inner sep=1pt] at (.48,-.27) {$a^{p-1}$};
\begin{scope}[shift={(5,0)}]
\draw (-2.0,0)--(2.0,0);
\foreach \i/\w in {-2/1,-1/-4,0/6,1/-4,2/1}{\draw (.84*\i,.08)--(.84*\i,-.08);\node[above] at (.84*\i,.10){$\w$};}
\node[below] at (-1.68,-.10){$s_j-2h$};\node[below] at (0,-.10){$s_j$};\node[below] at (1.68,-.10){$s_j+2h$};
\end{scope}
\end{tikzpicture}
\caption{Left, voltages and conductances of $S(a,\lambda)$. Right, the coefficients at five equally spaced arguments in the fourth difference.}
\label{fig:star}
\end{figure}

Let $tG$ multiply all conductances in $G$ by $t>0$. The parallel sum $\parallel_{j=1}^kG_j$ identifies equally labelled terminals in disjoint copies and keeps internal vertices distinct. At fixed $f$, the minimizations on the summands are independent, giving
\begin{equation}\label{eq:parallel}
 F_{\parallel_{j=1}^k t_jG_j}(f)=\sum_{j=1}^k t_jF_{G_j}(f).
\end{equation}
For completeness, on $X=\R^B/\mathrm{span}\{\one\}$ each $N_j=F_{G_j}^{1/p}$ for a connected star is a norm. Translation invariance and homogeneity were proved above, and zero energy forces a constant voltage. Adding two minimizing extensions and applying the triangle inequality in the weighted $\ell_p$ edge norm gives $N_j(f+g)\le N_j(f)+N_j(g)$. The same argument, or \eqref{eq:parallel}, gives a norm $N=(\sum_j N_j^p)^{1/p}$. The space $X$ has dimension two. By the symmetric form of John's ellipsoid theorem there is a Euclidean norm $|\cdot|_2$ with $N\le |\cdot|_2\le\sqrt2 N$. For $d_0=\min(p,2)$, concavity of $t^{d_0/2}$, the parallelogram identity and subadditivity of that power give
\[
 \frac{|x+y|_2^{d_0}+|x-y|_2^{d_0}}2
 \le (|x|_2^2+|y|_2^2)^{d_0/2}
 \le |x|_2^{d_0}+|y|_2^{d_0}.
\]
Thus the Euclidean norm is $d_0$-uniformly smooth with constant one in the convention of the cited theorem. These are the norm-equivalence and smoothness hypotheses of \cite[Theorem 1.3]{jlls}. Its nonzero weights rescale the corresponding stars by \eqref{eq:parallel}. This observation supplies context for approximation. The following lower bounds are proved directly.

\subsection{Spanning and positive separation}
\begin{lemma}\label{lem:span}
If $p\ne2$ and $s_1,\ldots,s_n\in(0,1)$ are distinct, the vectors $(H_{a,\lambda}(s_i))_{i=1}^n$ with $0<a<1$ and $\lambda>0$ span $\R^n$.
\end{lemma}
\begin{proof}
Suppose $d=(d_i)_{i=1}^n$ satisfies $\sum_i d_i H_{a,\lambda}(s_i)=0$ for all $a,\lambda$. Fix $a,s\in(0,1)$ and denote the minimizing $z$ in \eqref{eq:star} by $z_\lambda\in[0,1]$.

If $1<p<2$, testing $z=a$ gives
\[
 0\le\phi_a(z_\lambda)-\phi_a(a)\le\lambda|s-a|^p,\qquad
 |s-z_\lambda|^p\le\frac{H_{a,\lambda}(s)-\phi_a(a)}{\lambda}\le |s-a|^p.
\]
As $\lambda\downarrow0$, compactness and uniqueness of the minimum of $\phi_a$ give $z_\lambda\to a$. First pass to the limit in the annihilating relation, obtaining $\sum_i d_i\phi_a(a)=0$. Subtract this relation, divide by $\lambda$, and pass to the limit again using the squeeze above. Thus $\sum_i d_i|s_i-a|^p=0$ for all $a$.

If $p>2$, write $t=\lambda^{-1/(p-1)}$ and set $z=s+ty$. For $b=\phi_a'(s)$, convexity gives
\[
 \frac{\phi_a(s)-H_{a,\lambda}(s)}{t}
 =\sup_{y\in\R}\left\{-\frac{\phi_a(s+ty)-\phi_a(s)}t-|y|^p\right\}
 \le\sup_y(-by-|y|^p)=(p-1)p^{-q}|b|^q .
\]
Indeed the last supremum is attained at $y_*=-\sgn(b)(|b|/p)^{1/(p-1)}$, with $y_*=0$ for $b=0$. Evaluating the first supremum at this fixed $y_*$ and sending $t\downarrow0$ gives the same lower limit, by differentiability of $\phi_a$. Testing $y=0$ also shows the left side is nonnegative. Hence $H_{a,\lambda}(s)\to\phi_a(s)$ and the scaled difference has the displayed limit. As above, first take the unscaled limit in the relation, then subtract and divide by $t$. The positive factor $(p-1)p^{-q}$ cancels, giving $\sum_i d_i|\phi_a'(s_i)|^q=0$.

Put $\gamma=\min(p,q)\in(1,2)$. Write $g_i(a)=|s_i-a|^p$ in the first case and $g_i(a)=|\phi_a'(s_i)|^q$ in the second. In the latter case set
\[
 b_i(a)=\phi'_a(s_i)/p=(1-a)^{p-1}s_i^{p-1}-a^{p-1}(1-s_i)^{p-1}.
\]
The only zero is $s_i$, and $b_i'(s_i)=-(p-1)[s_i(1-s_i)]^{p-2}\ne0$. Factoring
$b_i(a)=(a-s_i)\int_0^1 b_i'(s_i+t(a-s_i))\,dt$ shows that near $s_i$,
$g_i(a)=B_i(a)|a-s_i|^\gamma$ with $B_i$ smooth and $B_i(s_i)>0$. In the first case $B_i=1$. Every other $g_j$ is smooth near $s_i$. Apply the centered second difference at $s_i$ to $\sum_j d_jg_j=0$ and divide by $h^\gamma$, where $h>0$ is sufficiently small. The $i$th term becomes $d_i(B_i(s_i+h)+B_i(s_i-h))$. Each other term is $O(h^{2-\gamma})$ by Taylor's formula. The limit is $2d_iB_i(s_i)=0$. This holds for each $i$, so the orthogonal complement of the span is zero.
\end{proof}
The distance-power interpretation for $p>2$ is explicit. With $T(x)=(x/(1-x))^{p-1}$ for $0<x<1$,
\[
 |\phi'_a(s)|^q=p^q(1-a)^p(1-s)^p|T(s)-T(a)|^q .
\]
For two or more distinct points, the associated symmetric matrices of distance powers also fit \cite[Theorem 2.3]{micchelli} with the scalar function $t^{\gamma/2}$ of squared distance. Lemma~\ref{lem:span} applies even for a single test by its direct proof.

\begin{proof}[Proof of Theorem~\ref{th:exact} for $p\ne2$]
Put $n=m+1$ and $f^{(i)}=f(s_i)$. Select stars $S_1,\ldots,S_n$ from Lemma~\ref{lem:span} whose evaluation vectors form the columns of an invertible matrix $A$. By \eqref{eq:parallel}, every point of the nonempty open set $A(0,\infty)^n$ is realized by positive conductances on $K_{3,n}$.

Let $Z_m$ be the set of evaluation vectors of all graphs with at most $m$ positive edges, including disconnected ones and retaining all three terminals. The endpoint count in Lemma~\ref{lem:net} gives only finitely many topologies up to relabelling after isolated internal vertices are dropped. On a fixed topology with $j$ edges, testing clamped minimizers for two conductance vectors $c,c'$ against each other gives
\[
 \norm{\ev_{\tests}(c)-\ev_{\tests}(c')}\le \sum_{e=1}^j|c_e-c'_e|,
\]
because every tested edge drop has absolute value at most one. For each positive integer $K$ partition $(0,K]^j$ into at most $(1+K/h)^j$ boxes of side at most $h$. Each image fits in an $n$-cube of side $2mh$. The total volume is at most $(1+K/h)^j(2mh)^n$, which tends to zero as $h\downarrow0$ because $j\le m<n$. The zero-edge topology contributes just the zero vector. A countable union over $K$ and a finite union over topologies give zero $n$-dimensional Lebesgue outer measure for $Z_m$.

To prove closedness, suppose $\ev_{\tests}(H_k)\to v$. Pass to one topology and then to a common subsequence on which each conductance $c_e^{(k)}$ converges in $[0,\infty]$ to $\bar c_e$ and every clamped minimizer $u_k^{(i)}$ converges in $[0,1]^V$ to $u^{(i)}$. This uses finitely many edges and tests and compactness of $[0,\infty]$ in the coordinate $c/(1+c)$. If $\bar c_e=\infty$, then $|D_eu_k^{(i)}|^p\le F_{H_k}(f^{(i)})/c_e^{(k)}\to0$ because the numerators are bounded. Contract each component of these edges. Every limit voltage is constant on it, so no two terminals can be identified: their entries are distinct at each test.

Keep all contracted vertex classes, including isolated ones. Delete zero-limit edges and loops, and add finite parallel conductances. The quotient $H_\infty$ has at most $m$ edges. Taking the limit of the finite positive edge contributions and using nonnegativity of all other terms gives
\[
 v_i\ge\sum_{0<\bar c_e<\infty}\bar c_e|D_eu^{(i)}|^p\ge F_{H_\infty}(f^{(i)}).
\]
Conversely, lift a clamped minimizer on the quotient to a function $w$ constant on each contracted class. All infinite-limit edges have exactly zero drop for this trial function, already at each $k$. All zero-limit edges have vanishing limiting contribution. On finite positive edges the contributions converge term by term. Thus
\[
 v_i=\lim_k F_{H_k}(f^{(i)})\le\lim_k E_{c^{(k)}}(w)=F_{H_\infty}(f^{(i)}).
\]
This holds at every test, so $v=\ev_{\tests}(H_\infty)\in Z_m$.

A nonempty open set contains a ball of positive volume. Choose $v\in A(0,\infty)^n\setminus Z_m$. As the complement of $Z_m$ is open, $\xi=\inf_{z\in Z_m}\norm{v-z}>0$. Realize $v$ on $K_{3,n}$. The asserted gap follows for every competitor.
\end{proof}

\subsection{Uniform estimates for the star energy}
Fix $p\ne2$, set $J=[1/3,2/3]$ and $\gamma=\min(p,q)$. For $s,a\in J$ and $\rho>0$ define
\begin{equation}\label{eq:kernel}
 K_\rho(s,a)=
 \begin{cases}
 H_{a,\rho}(s)-\phi_a(a),&1<p<2,\\
 \phi_a(s)-H_{a,\rho^{-(p-1)}}(s),&p>2 .
 \end{cases}
\end{equation}
When $a=s$, $z=s$ minimizes both terms in the objective in \eqref{eq:star}, giving $K_\rho(s,s)=0$.

\begin{lemma}[Local expansion and fourth derivative]\label{lem:kernel}
There exist $C>0$, $\eta_0>0$ and a smooth function $D_p$ on a neighborhood of $J$, with $d_p=\min_{s\in J}D_p(s)>0$, depending only on $p$, with the following property. For $s,a\in J$, $d=|s-a|>0$ and $\eta=\rho d^{\gamma-2}\le\eta_0$, one has
\begin{align}
 \left|\frac{K_\rho(s,a)}{\rho d^\gamma}-D_p(s)\right|&\le C(d+\eta),\label{eq:expand}\\
 |\partial_a^4 K_\rho(s,a)|&\le C\rho d^{\gamma-4}.\label{eq:four}
\end{align}
The derivative holds with $s$ and $\rho$ fixed.
\end{lemma}
\begin{proof}
Write $w=s-a$ and use $\lambda$ for the middle conductance in \eqref{eq:kernel}. The derivative in $z$ of the objective in \eqref{eq:star}, divided by $p$, is $\phi'_a(z)/p+\lambda J_p(z-s)$. It is strictly increasing. Its values at $a$ and $s$ have opposite signs, since $\phi'_a(a)=0$ and $\sgn(\phi'_a(s))=\sgn(w)$. Thus its root $z$ lies strictly between $a$ and $s$ and satisfies
\begin{equation}\label{eq:stat}
 \phi'_a(z)/p=\lambda J_p(s-z).
\end{equation}
In particular $0<(z-a)/w<1$, irrespective of the sign of $w$.

For $a,x,x+v$ in the open interval $(0,1)$ put
\[
 \mathcal A(a,x,v)=p^{-1}\int_0^1\phi''_a(x+tv)\,dt,\qquad
 \mathcal B(a,x,v)=\int_0^1(1-t)\phi''_a(x+tv)\,dt .
\]
Taylor's formula with integral remainder gives
\begin{align*}
 \phi'_a(x+v)&=\phi'_a(x)+pv\mathcal A(a,x,v),\\
 \phi_a(x+v)&=\phi_a(x)+v\phi'_a(x)+v^2\mathcal B(a,x,v).
\end{align*}
These functions are smooth there. In fact for $0<x<1$,
\[
 \phi''_a(x)/p=(p-1)\big[(1-a)^{p-1}x^{p-2}+a^{p-1}(1-x)^{p-2}\big].
\]
This is bounded above and away from zero when $a,x$ run over a compact neighborhood of $J$ in $(0,1)$.

\step{The case $1<p<2$}
Here $\lambda=\rho$, $\gamma=p$, and $\eta=\rho d^{p-2}$. Set $z=a+\eta w y$. Its location gives $y>0$ and $1-\eta y>0$. In \eqref{eq:stat}, use $J_p(s-z)=wd^{p-2}(1-\eta y)^{p-1}$ and divide by $\eta w$. The result is
\begin{equation}\label{eq:iftlow}
 y\mathcal A(a,a,\eta w y)=(1-\eta y)^{p-1}.
\end{equation}
Regard $(a,s,\eta)$ as independent variables. At $\eta=0$ the positive root is $y_0=1/\mathcal A(a,a,0)$. The $y$-derivative of the left side minus the right side there is $\mathcal A(a,a,0)>0$. Theorem~\ref{th:ift} gives a smooth local branch. For small positive $\eta$ it has $y>0$ and $1-\eta y>0$. When $w\ne0$, reversing the algebra in \eqref{eq:iftlow} produces the unique root of \eqref{eq:stat}. As $\eta d^2=\rho d^p$, expansion at $a$ gives
\begin{align*}
 K_\rho(s,a)&=\rho d^\gamma P(a,s,\eta),\\
 P(a,s,\eta)&=\eta y^2\mathcal B(a,a,\eta w y)+(1-\eta y)^p,\qquad P(a,s,0)=1 .
\end{align*}

\step{The case $p>2$}
Now $\lambda=\rho^{-(p-1)}$, $\gamma=q$ and $\eta=\rho d^{q-2}$. Set $C(a,s)=\mathcal A(a,a,w)>0$, so $\phi'_a(s)/p=wC(a,s)$. Write $z=s-\eta w y$, again with $y>0$, $1-\eta y>0$. Since $(q-1)(p-1)=1$, we have $\lambda(\eta d)^{p-1}=d$, whence $\lambda J_p(\eta w y)=w y^{p-1}$ even for $w<0$. Expanding the left side of \eqref{eq:stat} at $s$ and dividing by $w$ yields
\begin{equation}\label{eq:ifthigh}
 C(a,s)-\eta y\mathcal A(a,s,-\eta w y)=y^{p-1}.
\end{equation}
At $\eta=0$ the positive root is $y_0=C(a,s)^{1/(p-1)}$. The derivative of left minus right in $y$ is $-(p-1)y_0^{p-2}\ne0$. Theorem~\ref{th:ift} gives a smooth local positive branch, again representing the minimizer for $w\ne0$ and small positive $\eta$. Now $\lambda|\eta w y|^p=\eta d^2 y^p$ and $\eta d^2=\rho d^q$. The value expansion at $s$ gives $K_\rho=\rho d^\gamma P$ with
\[
 P(a,s,\eta)=p C(a,s)y-\eta y^2\mathcal B(a,s,-\eta w y)-y^p,\quad
 P(a,s,0)=(p-1) C(a,s)^q .
\]

\step{Uniformity and differentiation}
Equations \eqref{eq:iftlow} and \eqref{eq:ifthigh} are smooth in independent variables near the graph $(a,s,0,y_0(a,s))$, including $a=s$. The fractional powers are evaluated on positive bases there. Cover $J^2$ by finitely many smaller open parameter neighborhoods whose closures lie inside implicit-function neighborhoods. Shrink a common positive $\eta_0\le1$ so their products with $[0,\eta_0]$ still lie in the respective domains, with $y>0$ and $1-\eta y>0$. For $a\ne s$ and $\eta>0$, locally defined branches agree on overlaps by the unique minimizing $z$ (with $\rho=\eta d^{2-\gamma}$). Continuity extends agreement to $a=s$ and $\eta=0$. Thus $P$ and all its partial derivatives through order four are uniformly bounded on this compact parameter set. This continuation concerns the independent parameter $\eta$. The substitution $\eta=\rho d^{\gamma-2}$ will only be made for $d>0$.

Evaluating at the diagonal gives
\[
 D_p(s)=P(s,s,0)=
 \begin{cases}
 1,&1<p<2,\\
 (p-1)\big[(p-1)[s(1-s)]^{p-2}\big]^q,&p>2 .
 \end{cases}
\]
Indeed $C(s,s)=\phi''_s(s)/p=(p-1)[s(1-s)]^{p-2}$ by the displayed formula for $\phi''$. This proves smoothness and positivity of $D_p$ near $J$. Bounded first derivatives along the segments varying $a$ to $s$ and $\eta$ to zero give $|P(a,s,\eta)-P(s,s,0)|\le C_p(d+\eta)$, proving \eqref{eq:expand}.

Fix $s,\rho$ and differentiate on one side of $a=s$. For $1\le j\le4$, the derivatives in $a$ satisfy
$|(d^\gamma)^{(j)}|\le C_p d^{\gamma-j}$ and $|\eta^{(j)}|\le C_p\eta d^{-j}$ by the power rule. A term in the $j$th derivative of $P(a,s,\eta(a))$ is a constant times
\[
 ( \partial_a^\alpha \partial_\eta^k P)\prod_{\nu=1}^k \eta^{(j_\nu)}(a),
 \qquad \alpha+\sum_{\nu=1}^k j_\nu=j,\quad j_\nu\ge1 .
\]
For $k=0$ the product is one. Each term is bounded by $C_p d^{-j}$ because $\eta\le1$ and $d\le1$. In Leibniz's rule for $\partial_a^4(\rho d^\gamma P)$, the term with $j$ derivatives on $P$ is bounded by a constant times $\rho d^{\gamma-(4-j)}d^{-j}=\rho d^{\gamma-4}$. This proves \eqref{eq:four}.
\end{proof}

\subsection{A cube realized by positive reweighting}
\begin{proposition}\label{prop:cube}
Fix $p\ne2$. There is $c_*=c_*(p)>0$ such that for every integer $n\ge1$ there exist $3/8<s_1<\cdots<s_n<5/8$, a fixed list of $10n+1$ positively weighted three-arm stars, and $v_0\in\R^n$ with the following property. For $\tests=(f(s_i))_{i=1}^n$, each $v\in v_0+[-c_*n^{-3},c_*n^{-3}]^n$ equals $\ev_{\tests}(G)$ for a positive parallel reweighting $G$ of the listed stars satisfying \eqref{eq:compare}.
\end{proposition}
\begin{proof}
\step{Placement and fourth differences}
Set $\Delta=1/(4(n+1))$, $s_i=3/8+i\Delta$ for $1\le i\le n$, and
$h=\kappa\Delta$, $\rho=\eta_*h^{2-\gamma}$, where $0<\kappa<1/4$ and $0<\eta_*\le\eta_0$ will be chosen depending only on $p$. For $1\le j\le n$ and $\ell\in\{-2,-1,0,1,2\}$ put $a_{j\ell}=s_j+\ell h$. Since $2h<\Delta$, even the two extreme shifted points lie in $(3/8,5/8)\subset J$. Form the matrix
\begin{equation}\label{eq:diff}
 A_{ij}=\sum_{\ell=-2}^2 b_\ell K_\rho(s_i,a_{j\ell}),\qquad
 (b_{-2},b_{-1},b_0,b_1,b_2)=(1,-4,6,-4,1).
\end{equation}
On the diagonal the central term is zero. In the four remaining terms $d=|\ell|h$ and $\rho d^{\gamma-2}\le\eta_*$. As $\sum_{\ell\ne0}b_\ell|\ell|^\gamma=2^{\gamma+1}-8$, \eqref{eq:expand} gives, with a uniform constant $C_1=C_1(p)$,
\[
 \left|\frac{A_{ii}}{\rho h^\gamma}-(2^{\gamma+1}-8)D_p(s_i)\right|\le C_1(h+\eta_*).
\]
Put $b_*=(8-2^{\gamma+1})d_p>0$ since $\gamma<2$.

For $i\ne j$ and $a\in[s_j-2h,s_j+2h]$, let $k=|i-j|$. Then
$|s_i-a|\ge(k-2\kappa)\Delta\ge h$, and $\rho|s_i-a|^{\gamma-2}\le\eta_*$. The entire integration interval avoids $s_i$. The forward difference $g(x+h)-g(x)$ equals $\int_0^h g'(x+t)\,dt$. Iterating four times at $x=s_j-2h$ gives exactly the coefficients in \eqref{eq:diff} and yields
\[
 A_{ij}=\int_{[0,h]^4}\partial_a^4K_\rho(s_i,s_j-2h+t_1+t_2+t_3+t_4)\,dt_1\,dt_2\,dt_3\,dt_4 .
\]
Equation \eqref{eq:four} and at most two indices $j$ at each distance $k$ give
\[
 \sum_{j\ne i}|A_{ij}|\le 2C\rho h^4\Delta^{\gamma-4}
          \sum_{k=1}^\infty(k-2\kappa)^{\gamma-4}
 \le C_2\rho h^\gamma\kappa^{4-\gamma}.
\]
Here $k-2\kappa\ge k/2$ and $\gamma-4<-2$, so $C_2$ depends only on $p$. Choose $\kappa$ small enough that $C_2\kappa^{4-\gamma}\le b_*/4$ and $C_1\kappa\le b_*/8$ (since $h\le\kappa$). Next choose $\eta_*>0$ with $\eta_*\le\eta_0$ and $C_1\eta_*\le b_*/8$. Since $\rho h^\gamma=\eta_*h^2$, this gives
\begin{equation}\label{eq:dominance}
 |A_{ii}|-\sum_{j\ne i}|A_{ij}|\ge c_0h^2,\qquad c_0=b_*\eta_*/2 .
\end{equation}
For an index $i$ with $|x_i|=\norm{x}$, the reverse triangle inequality in row $i$ yields $\norm{Ax}\ge c_0h^2\norm{x}$.

\step{Replacing the limiting terms by finite stars}
Use the following parameters to write $K_\rho(s,a)=\tau(H_{a,\lambda}(s)-\psi_a(s))$:
\[
 ( \tau,\lambda,\psi_a(s))=
 \begin{cases}(1,\rho,\phi_a(a)),&1<p<2,\\(-1,\rho^{-(p-1)},\phi_a(s)),&p>2. \end{cases}
\]
For $1<p<2$, $0\le H_{a,t}(s)-\phi_a(a)\le t|s-a|^p$ by testing $z=a$, so take $t$ small. For $p>2$, let $z_t$ minimize at middle conductance $t$. Testing $z=s$ gives $t|z_t-s|^p\le\phi_a(s)$. On $[0,1]$, $|\phi_a'|\le2p$, so
\[
 0\le\phi_a(s)-H_{a,t}(s)\le |\phi_a(s)-\phi_a(z_t)|\le
 2p(\phi_a(s)/t)^{1/p}.
\]
In this case take $t$ large. For each $a=a_{j\ell}$ the list of tests is finite, so one finite positive $t_{j\ell}$ works for all rows with error at most $c_0h^2/(32n)$. Write $S_{j\ell}=S(a_{j\ell},\lambda)$, $T_{j\ell}=S(a_{j\ell},t_{j\ell})$ and $f^{(i)}=f(s_i)$. Define
\[
 \widetilde A_{ij}=\sum_{\ell=-2}^2\tau b_\ell
 \big(F_{S_{j\ell}}(f^{(i)})-F_{T_{j\ell}}(f^{(i)})\big).
\]
Since $\sum_\ell|b_\ell|=16$, the error in each entry is at most $16c_0h^2/(32n)$. For a matrix $M$ let $\|M\|_{\infty\to\infty}=\max_i\sum_j|M_{ij}|$, the induced maximum norm. Summing entry errors across each row and using \eqref{eq:dominance} gives
\[
 \|\widetilde A-A\|_{\infty\to\infty}\le c_0h^2/2,\qquad
 \norm{\widetilde A x}\ge(c_0h^2/2)\norm x .
\]
Hence $\widetilde A$ is injective, and being square it is invertible, with inverse norm at most $2/(c_0h^2)$.

\step{Positive conductances and cube radius}
Let $S_{\rm unit}$ be the three-arm star of conductances $(1,1,1)$. For $x\in[-1,1]^n$, define
\[
 \alpha_{j\ell}^{\pm}(x)=\frac{2|b_\ell|\pm\tau b_\ell x_j}{n}\ge\frac{|b_\ell|}{n}>0.
\]
Form $G_x$ by putting $S_{\rm unit}$, all $\alpha^+_{j\ell}(x)S_{j\ell}$ and all $\alpha^-_{j\ell}(x)T_{j\ell}$ in parallel, with distinct centres. There are exactly $1+2\cdot5n$ stars, all finite and positive. Put $v_0=\ev_{\tests}(G_{\mathbf0})$. By \eqref{eq:parallel} the constant weight terms cancel upon subtraction, leaving
\[
 \ev_{\tests}(G_x)-v_0=n^{-1}\widetilde A x .
\]
For any $w$ with $\norm w\le c_0h^2/(2n)$, the choice $x=n\widetilde A^{-1}w$ lies in $[-1,1]^n$ and realizes $v_0+w$. As $n+1\le2n$,
\[
 \frac{c_0h^2}{2n}=\frac{c_0\kappa^2}{32n(n+1)^2}\ge c_*n^{-3},
 \qquad c_*=\frac{c_0\kappa^2}{128}>0 .
\]

\step{Comparison for every boundary voltage}
In every unscaled star used above, the first and third conductances are at most one. Testing its centre at $z=f_2$ bounds its energy by $|f_1-f_2|^p+|f_3-f_2|^p\le\triE(f)$, independently of the middle conductance. The sum of the weights of the paired stars is
$\sum_{j,\ell}(\alpha^+_{j\ell}+\alpha^-_{j\ell})=n(4/n)\sum_\ell|b_\ell|=64$.
The unit star gives the additional one in the upper bound. For every $z$, summing
$|f_a-f_b|^p\le2^{p-1}(|f_a-z|^p+|f_b-z|^p)$ over the three unordered pairs gives
$\triE(f)\le2^p\sum_{a\in B}|f_a-z|^p$. Minimizing in $z$ and using positivity of all summands yields
$2^{-p}\triE(f)\le F_{S_{\rm unit}}(f)\le F_{G_x}(f)\le65\triE(f)$.
\end{proof}

\section{The approximation lower bound}\label{sec:volume}
\begin{proof}[Proof of Theorem~\ref{th:approx}]
Put $U=195$ and let $c_*$ be as in Proposition~\ref{prop:cube}. For sufficiently small $\varepsilon>0$ set
\[
 t_\varepsilon=\left(\frac{c_*}{8U\varepsilon}\right)^{1/3},\qquad
 n=\lfloor t_\varepsilon\rfloor,\qquad r_n=c_*n^{-3},\qquad \delta=U\varepsilon .
\]
Choose $\varepsilon$ so that $t_\varepsilon\ge2$ and $\delta<1$. Then $t_\varepsilon/2\le n\le t_\varepsilon$, so $n$ is bounded above and below by positive multiples of $\varepsilon^{-1/3}$ depending only on $p$, and $r_n\ge8U\varepsilon$. With the tests in the proposition, every $v$ in $Q_n=v_0+[-r_n,r_n]^n$ has a positive realization $G_v$ on $K_{3,10n+1}$. At each test $f^{(i)}=f(s_i)$, \eqref{eq:compare} gives
\[
 0<2^{-p}\le v_i=F_{G_v}(f^{(i)})\le 65\big(1+s_i^p+(1-s_i)^p\big)\le U .
\]
Thus relative errors at these tests are defined, and relative error at most $\varepsilon$ implies absolute error at most $U\varepsilon$.

Fix an integer $m\ge1$. Suppose every $v\in Q_n$ has some competitor $H_v$ with at most $m$ edges and $|F_{H_v}(f^{(i)})-v_i|\le\varepsilon v_i$ for all $i$. Then all its test energies are at most $(1+\varepsilon)U\le2U$. Every test has oscillation one and minimum gap between distinct entries at least $g=3/8$. Apply Lemma~\ref{lem:net} with energy bound $2U$ and mesh accuracy $\delta=U\varepsilon$. A single set of centres $\mathcal N$ covers all the competitor vectors to within $U\varepsilon$. The triangle inequality and subadditivity of $n$-dimensional volume give
\begin{equation}\label{eq:volume}
 Q_n\subset\bigcup_{z\in\mathcal N}(z+[-2U\varepsilon,2U\varepsilon]^n),
 \qquad (2r_n)^n\le|\mathcal N|(4U\varepsilon)^n .
\end{equation}
Here $r_n/(2U\varepsilon)\ge4$. Taking logarithms in \eqref{eq:volume} and using \eqref{eq:net} yields
\begin{align*}
 n\log4&\le\log|\mathcal N|\\
 &\le\log(m+1)+2m\log(2m+3)
       +m\log\left(2+\frac{2mL}{U\varepsilon}\right)
 \le C_p m\log(C_pm/\varepsilon),
\end{align*}
where $L=\max\{1,(p-1)(2U/g)^q\}$. For the last bound, $m+1\le2m$, $2m+3\le5m$, and $2+2mL/(U\varepsilon)\le(2+2L/U)m/\varepsilon$ for $m\ge1$, $0<\varepsilon<1$. If $m\le n$, then $m\le C'_p\varepsilon^{-1/3}$ and, for sufficiently small $\varepsilon$,
$\log(C_pm/\varepsilon)\le\log(C_pC'_p\varepsilon^{-4/3})\le C''_p\log(1/\varepsilon)$.
Using the lower bound on $n$ now gives
\[
 m\ge b_p\,T_\varepsilon,\qquad T_\varepsilon=\frac{\varepsilon^{-1/3}}{\log(1/\varepsilon)}
\]
for some $b_p>0$. If $m>n$ the same conclusion holds after decreasing $b_p$, since $n\ge c'_p\varepsilon^{-1/3}$ and $\log(1/\varepsilon)\ge1$ for small $\varepsilon$.

Thus $m\ge b_pT_\varepsilon$ is necessary for the assumed approximation of \emph{every} point of $Q_n$. Choose $m=\lfloor b_pT_\varepsilon/2\rfloor$. This is at least one for small $\varepsilon$ and violates the necessary condition. There is therefore a single $v\in Q_n$ such that every competitor with at most $m$ edges has relative error greater than $\varepsilon$ at some test. Any competitor passing all tests has at least $m+1>b_pT_\varepsilon/2$ edges. Its source $G_v$ satisfies \eqref{eq:compare}, and $N=10n+1\le C_p\varepsilon^{-1/3}$ upon enlarging $C_p$. Taking $c_p=b_p/2$ and choosing $\varepsilon_p$ to meet the preceding smallness conditions proves the theorem. A competitor satisfying \eqref{eq:approx} passes every test, which gives the asserted bound on $M_p^\star$.
\end{proof}

Equivalently, choose $\varepsilon_n=c_*/(8Un^3)$. For all sufficiently large integers $n$ the same argument, with that exact grid size, gives a source with $30n+3$ edges whose relative $\varepsilon_n$-approximations require at least a positive multiple (depending only on $p$) of $n/\log n$ edges, since $\log(1/\varepsilon_n)=3\log n+\log(8U/c_*)$. Whether the logarithmic loss can be removed for unrestricted replacement graphs remains a question for further work.

\section*{Acknowledgments}
 OpenAI's GPT-6.2 Astra was used as a research-assistance tool during the development of this work, including the exploration of proof strategies, the development of mathematical arguments, and the review of proof drafts. The author independently reviewed and verified the mathematical results and proofs presented in this paper and takes full responsibility for their correctness and content. I am grateful to Dr. Chunyang Hu for helping me check all the proofs and revise the manuscript.

\bibliographystyle{plain}
\bibliography{references}

@article{cao,
  author        = {Cao, S. and Gu, Q. and Qiu, H.},
  title         = {$p$-Energies on p.c.f. self-similar sets},
  journal       = {Advances in Mathematics},
  volume        = {405},
  year          = {2022},
  pages         = {108517},
  doi           = {10.1016/j.aim.2022.108517},
  eprint        = {2112.10932},
  archivePrefix = {arXiv}
}

@article{dorfler,
  author  = {D{\"o}rfler, F. and Bullo, F.},
  title   = {Kron reduction of graphs with applications to electrical networks},
  journal = {IEEE Transactions on Circuits and Systems I: Regular Papers},
  volume  = {60},
  year    = {2013},
  pages   = {150--163},
  doi     = {10.1109/TCSI.2012.2215780}
}

@inproceedings{jlls,
  author        = {Jambulapati, A. and Lee, J. R. and Liu, Y. P. and Sidford, A.},
  title         = {Sparsifying sums of norms},
 booktitle = {64th IEEE Annual Symposium on Foundations
             of Computer Science (FOCS 2023)},
  year          = {2023},
  pages         = {1953--1962},
  doi           = {10.1109/FOCS57990.2023.00119},
  eprint        = {2305.09049},
  archivePrefix = {arXiv},
  note          = {Extended version}
}

@article{klimm,
  author  = {Klimm, M. and Pfetsch, M. E. and Raber, R. and Skutella, M.},
  title   = {Reduction of potential-based flow networks},
  journal = {Mathematics of Operations Research},
  volume  = {48},
  year    = {2023},
  pages   = {2287--2303},
  doi     = {10.1287/moor.2022.1338}
}

@article{micchelli,
  author  = {Micchelli, C. A.},
  title   = {Interpolation of scattered data: distance matrices and conditionally positive definite functions},
  journal = {Constructive Approximation},
  volume  = {2},
  year    = {1986},
  pages   = {11--22},
  doi     = {10.1007/BF01893414}
}

@inproceedings{mosenzon,
  author    = {Krauthgamer, R. and Mosenzon, R.},
  title     = {Exact flow sparsification requires unbounded size},
  booktitle = {ACM--SIAM Symposium on Discrete Algorithms},
  year      = {2023},
  pages     = {2354--2367},
  doi       = {10.1137/1.9781611977554.ch91}
}

@inproceedings{rika,
  author        = {Krauthgamer, R. and Rika, I.},
  title         = {Mimicking networks and succinct representations of terminal cuts},
  booktitle     = {ACM--SIAM Symposium on Discrete Algorithms},
  year          = {2013},
  pages         = {1789--1799},
  doi           = {10.1137/1.9781611973105.128},
  eprint        = {1207.6246},
  archivePrefix = {arXiv},
  note          = {Preprint}
}

@phdthesis{raber,
  author  = {Raber, R. K. B.},
  title   = {Optimization, Reduction, and Robustness of Potential-Based Flow Networks},
  school  = {Technische Universit{\"a}t Berlin},
  year    = {2022},
  doi     = {10.14279/depositonce-15605},
  type    = {Doctoral dissertation}
}

@article{siegel,
  author        = {Siegel, J. W.},
  title         = {Optimal approximation of zonoids and uniform approximation by shallow neural networks},
  journal       = {Constructive Approximation},
  volume        = {62},
  year          = {2025},
  pages         = {441--469},
  doi           = {10.1007/s00365-025-09712-9},
  eprint        = {2307.15285},
  archivePrefix = {arXiv}
}

@article{schaft,
  author  = {van der Schaft, A. and Besselink, B. and Huijzer, A.-M.},
  title   = {Kron reduction of nonlinear networks},
  journal = {IEEE Control Systems Letters},
  volume  = {8},
  year    = {2024},
  pages   = {556--561},
  doi     = {10.1109/LCSYS.2024.3398194}
}

\end{document}